\documentclass[10pt,oneside,english]{amsart}
\usepackage[T1]{fontenc}
\usepackage[utf8]{inputenc}
\usepackage{color}
\usepackage{babel}
\usepackage{cprotect}
\usepackage{float}
\usepackage{enumitem}
\usepackage{amstext}
\usepackage{amsthm}
\usepackage{amssymb}
\usepackage{setspace}
\usepackage{microtype}
\usepackage[pdfusetitle,
 bookmarks=true,bookmarksnumbered=false,bookmarksopen=false,
 breaklinks=false,pdfborder={0 0 1},backref=false,colorlinks=true]
 {hyperref}
\hypersetup{
 pdfborderstyle=,allcolors=magenta}

\makeatletter

\floatstyle{ruled}
\newfloat{algorithm}{tbp}{loa}
\providecommand{\algorithmname}{Algorithm}
\floatname{algorithm}{\protect\algorithmname}

\numberwithin{equation}{section}
\numberwithin{figure}{section}
\newenvironment{lyxcode}
	{\par\begin{list}{}{
		\setlength{\rightmargin}{\leftmargin}
		\setlength{\listparindent}{0pt}% needed for AMS classes
		\raggedright
		\setlength{\itemsep}{0pt}
		\setlength{\parsep}{0pt}
		\normalfont\ttfamily}%
	 \item[]}
	{\end{list}}

\@ifundefined{date}{}{\date{}}
\usepackage{babel}
\usepackage{calrsfs}
\usepackage{sansmath}

\let\cal=\mathcal

\AtBeginDocument{
  
}

\providecommand{\theoremname}{Theorem}
\theoremstyle{plain}
\newtheorem{thm}{\protect\theoremname}\providecommand{\lemmaname}{Lemma}
\newtheorem{lem}[thm]{\protect\lemmaname}\providecommand{\propositionname}{Proposition}
\newtheorem{prop}[thm]{\protect\propositionname}\providecommand{\corollaryname}{Corollary}
\newtheorem{cor}[thm]{\protect\corollaryname}

\makeatother

\providecommand\theoremname{Theorem}
\providecommand\lemmaname{Lemma}
\providecommand\propositionname{Proposition}
\providecommand\corollaryname{Corollary}
\usepackage{listings}

\begin{document}
\title[Polytopes, Multiplication Tables, and Codes]{Exponent-Vector Polytopes, Multiplication Tables, and Polynomial Codes}
\author{Po-Yi Huang}
\author{Wen-Fong Ke}
\address{Department of Mathematics, National Cheng Kung University, Tainan
701, Taiwan}
\email{pyhuang@ncku.edu.tw}
\email{wfke@mail.ncku.edu.tw}
\begin{abstract}
For $n\in\mathbb{N}$, we investigate the convex hull ${\cal P}_{n}$
of the integer lattice points naturally associated with the integers
$1,2,\dots,n$. The vertex count $v_{n}$ of ${\cal P}_{n}$ is the
$n$-th entry of the sequence OEIS A335152 in the Online Encyclopedia
of Integer Sequences. We show that the vertices of ${\cal P}_{n}$
can be characterized through vertex-loss thresholds obtained from
certain linear programming problems. A two-point version of the vertex-loss
thresholds leads to an arithmetic characterization of $\mathcal{U}_{n}$,
whose elements are the exponent vectors of precisely those integers
whose squares occur exactly once in the $1$-to-$n$ multiplication
table; its cardinality $u_{n}$ is the $n$-th entry of OEIS A064047.
A cut-off algorithmic framework is designed to compute sets ${\cal V}_{n}$,
${\cal U}_{n}$, and numbers $v_{n}$, $u_{n}$ for large~$n$. Finally,
applying Maier and Tenenbaum's divisor-pair theorem, we deduce that
$\lim_{n\to\infty}v_{n}/n=\lim_{n\to\infty}u_{n}/n=0$. 
\end{abstract}

\keywords{{\small convex hull, polytopes, divisor pairs, OEIS A064047, OEIS A335152}}
\subjclass[2000]{{\small Primary 52B05, 11B75, 11N37} }
\maketitle

\section{Introduction and setups}

\global\long\def\Symd{\mathbin{\triangle}}%
\global\long\def\sa{\mathbin{\triangle}}%
\global\long\def\sd{\mathbin{\nabla}}%
\global\long\def\bn{[n]}%
\global\long\def\cN{{\cal N}}%
\global\long\def\cD{{\cal D}}%
\global\long\def\cS{{\cal S}}%
\global\long\def\bN{\mathbb{N}}%
\global\long\def\bZ{\mathbb{Z}}%
\global\long\def\bQ{\mathbb{Q}}%
\global\long\def\bR{\mathbb{R}}%
\global\long\def\cQn{{\cal Q}_{n}}%
\global\long\def\vgn{\varGamma_{n}}%
\global\long\def\cIn{{\cal I}_{n}}%
\global\long\def\Bigabs#1{\Big|#1\Big|}%
\global\long\def\Vn{{\cal V}_{n}}%
\global\long\def\Pn{{\cal P}_{n}}%
\global\long\def\op#1{\operatorname{#1}}%
\global\long\def\bigabs#1{\big|#1\big|}%
\global\long\def\abs#1{|#1|}%
\global\long\def\bra#1{(#1)}%
\global\long\def\Hn{[n]}%
\global\long\def\bigbra#1{\big(#1\big)}%
\global\long\def\Bigbra#1{\Big(#1\Big)}%
\global\long\def\expvec{\star}%
\global\long\def\conv{\operatorname{conv}}%
Let $n$ be a positive integer, and denote by $[n]$ the set $\{1,2,\dots,n\}$.
For $a\in\mathbb{N}$, we put $a[n]=\{a,2a,\dots,na\}$, and for a
nonempty finite set $A=\{a_{1},a_{2},\dots,a_{k}\}$ of positive integers,
set 
\[
\Delta_{n}(A)=\Delta_{n}(a_{1},\ldots,a_{k})=a_{1}\Hn\Symd\cdots\Symd a_{k}\Hn,
\]
the symmetric difference of the sets $a_{1}\Hn,\dots,a_{k}\Hn$. The
cardinality of $\Delta_{n}(A)$ is the weight relevant to the associated
code construction in certain linear codes in a polynomial near-ring
(see \cite{Pilz}). Set 
\[
\delta_{n}(A)=\delta_{n}(a_{1},\ldots,a_{k})=|\Delta_{n}(a_{1},\ldots,a_{k})|.
\]
It is conjectured that 
\begin{equation}
\delta_{n}(a_{1},\ldots,a_{k})\geq n\quad\text{for distinct }a_{1},a_{2},\dots,a_{k}\in\bN,\,k\geq1.\label{eq:conj}
\end{equation}
Since $\delta_{n}(1)=|[n]^{\expvec}|=n$, upon setting 
\[
\bar{\delta}_{n}=\min\{\delta_{n}(a_{1},\ldots,a_{k})\mid a_{1},a_{2},\dots,a_{k}\in\bN\text{ distinct},\,k\geq1\},
\]
we see that $\bar{\delta}_{n}\leq n$, and (\ref{eq:conj}) is equivalent
to the assertion that
\begin{equation}
\bar{\delta}_{n}=n.\label{eq:conj1}
\end{equation}

It is known that (\ref{eq:conj1}) is true if $n\le8$ (see~\cite{HoldridgeP,Pilz})
or $n$ sufficiently large (see~\cite{HoldridgeP}), and (\ref{eq:conj})
holds if $k\leq3$ (see~\cite{KM}) or $\{a_{1},a_{2},\ldots,a_{k}\}=\{1,2,\ldots,k\}$
(see~\cite{HKP,PS}). There are also combinatorial problems motivated
by the conjecture (see~\cite{CCP}).

We have a somewhat intuitive argument showing (\ref{eq:conj1}) is
true for all $n$ with $n\leq7$ using the vertices of the convex
hull ${\cal P}_{n}$ of the lattice points naturally associated with
$[n]$. We will present this argument below after introducing the
required language. The same language is needed for the main results
of the paper.

Write the prime factorization of $m\in\bN$ as
\begin{equation}
m={\textstyle \prod_{k\geq1}}p^{m_{k}}_{k},\label{eq:prime_fac}
\end{equation}
where $p_{k}$ denotes the $k$-th prime and $m_{k}\geq0$ for all
$k$. The sequence $(m_{1},m_{2},\dots)$ has finite support. We define
the \textit{exponent vector of $m$} by 
\begin{equation}
m^{\expvec}=(m_{1},m_{2},\ldots),\label{eq:expvec}
\end{equation}
and call $m$ the \textit{label} of the vector $m^{\expvec}$. We
will also make use of the prime exponent functions $\epsilon_{q}$,
$q$ a prime. For any integer $b$, $\epsilon_{q}(b)$ is the largest
integer $\ell$ such that $q^{\ell}$ is a divisor of $b$. Thus,
for $m$ in (\ref{eq:prime_fac}), we have $\epsilon_{p_{k}}(m)=m_{k}$
for all~$k$.

For a nonempty finite set $A\subseteq\bN$, put 
\begin{equation}
A^{\star}=\{m^{\expvec}\mid m\in A\}.\label{eq:expvec_set}
\end{equation}
If $s$ is the largest element of $A$, only the first $\pi(s)$ coordinates
are needed, where $\pi$ is the prime counting function. This way,
$A$ is associated naturally with a finite set of lattice points in
$\bR^{\pi(s)}$. 

Under the encoding of (\ref{eq:expvec}) and (\ref{eq:expvec_set}),
multiplication becomes vector addition: for $a\in\mathbb{N}$, $(a[n])^{\expvec}=[n]^{\expvec}+a^{\expvec}$,
which is simply the translation of $[n]^{\expvec}$ by the vector~$a^{\expvec}$.
Thus, the symmetric-difference problem can be expressed using translates
of the same finite point set. Namely, for distinct integers $a_{1},a_{2},\dots,a_{k}\in\mathbb{N}$,
we have 
\[
\delta_{n}(a_{1},\dots,a_{k})=|a_{1}[n]\sa\dots\sa a_{k}[n]|=|([n]^{\expvec}+a^{\expvec}_{1})\sa\dots\sa([n]^{\expvec}+a^{\expvec}_{k})|.
\]

Consider the convex hull 
\[
{\cal P}_{n}=\op{conv}([n]^{\expvec})
\]
of $[n]^{\expvec}$ in $\mathbb{R}^{\pi(n)}$ with Cartesian coordinates.
Denote by ${\cal V}_{n}$ the set of vertices of ${\cal P}_{n}$ and
let $v_{n}=|{\cal V}_{n}|$. As ${\cal P}_{n}$ is the convex hull
of $[n]^{\expvec}$, we have ${\cal V}_{n}\subseteq[n]^{\expvec}$.
For example,
\begin{align*}
{\cal V}_{1} & =\{1\}^{\expvec}, & {\cal V}_{2} & =\{1,2\}^{\expvec}, & {\cal V}_{3} & =\{1,2,3\}^{\expvec},\\
{\cal V}_{4} & =\{1,3,4\}^{\expvec}, & {\cal V}_{5} & =\{1,3,4,5\}^{\expvec}, & {\cal V}_{6} & =\{1,3,4,5,6\}^{\expvec},\\
{\cal V}_{7} & =\{1,3,4,5,6,7\}^{\expvec}, & {\cal V}_{8} & =\{1,3,5,6,7,8\}^{\expvec}, & {\cal V}_{9} & =\{1,5,7,8,9\}^{\expvec}.
\end{align*}
Furthermore, the convex hull of $[n]^{\expvec}+a^{\expvec}$ is exactly
${\cal P}_{n}+a^{\expvec}$, and if $b^{\expvec}$ is a vertex of
${\cal P}_{n}$, then $b^{\expvec}+a^{\expvec}$ is a vertex of ${\cal P}_{n}+a^{\expvec}$,
and vice versa. When considering 
\[
([n]^{\expvec}+a^{\expvec}_{1})\sa\dots\sa([n]^{\expvec}+a^{\expvec}_{k})
\]
for distinct positive integers $a_{1},a_{2},\dots,,a_{k}$, it can
happen that a vertex of one translate lies in another translate. By
choosing the outermost translate in each vertex's exposing direction,
one obtains a distinct point that occurs only once.\footnote{One may argue formally as the following: For a vertex $u$ of ${\cal P}_{n}$,
the strict separation theorem can be applied to get a linear functional
$L_{u}$ which maximizes uniquely on $u$; then a desired vector $u'$
would be one which satisfies $L_{u}(u')\geq L_{u}(v)$ for all $v\in\cup_{i}([n]^{\expvec}+a^{\expvec}_{i})$.} Therefore, 
\begin{equation}
|([n]^{\expvec}+a^{\expvec}_{1})\sa\dots\sa([n]^{\expvec}+a^{\expvec}_{k})|\geq v_{n}.\label{eq:vertex_bound}
\end{equation}
This yields a lower bound $v_{n}$ for the code-related symmetric
difference. 

Next, we make two easy observations. Let $a_{1},a_{2},\dots,a_{k}\in\bN$
be distinct, where $k\geq1$. Since $\delta_{n}(ta_{1},\dots,ta_{k})=\delta_{n}(a_{1},\dots,a_{k})$
for all $t\in\bN$, we may assume that $\gcd(a_{1},a_{2},\dots,a_{k})=1$.
\begin{enumerate}
\item (Parity) $\delta_{n}(a_{1},\ldots,a_{k})\equiv kn\pmod 2$. Indeed,
an element belongs to a symmetric difference precisely when it occurs
in an odd number of the sets. Therefore, modulo $2$, 
\[
\delta_{n}(a_{1},\ldots,a_{k})\equiv{\textstyle \sum^{k}_{i=1}}|[n]^{\expvec}+a^{\expvec}_{i}|=kn.
\]
In particular, when $n$ is even, so is $\bar{\delta}_{n}$.
\item (Prime antenna) Suppose that $q=n+1$ is prime. Partition $\{a_{1},\ldots,a_{k}\}$
into $A$ and $B$, according as $q\nmid a_{i}$ or $q\mid a_{i}$.
Since $\gcd(a_{1},\ldots,a_{k})=1$, we have $A\neq\varnothing$.
As $q$ is prime, no element of $\Delta_{n}(A)$ is divisible by $q$.
Hence
\[
\Delta_{q}(a_{1},\ldots,a_{k})=\Delta_{n}(A)\sqcup\bigl(qA\sa(\Delta_{q}(B))\bigr),
\]
where $\sqcup$ denotes disjoint union. Moreover, $qA\sa(\Delta_{q}(B))$
is nonempty: if $B=\varnothing$, it equals $qA$; otherwise, $q\cdot\max B$
belongs to it. Consequently, 
\[
\begin{aligned}\delta_{q}(a_{1},\ldots,a_{k}) & =\delta_{n}(A)+|qA\mathbin{\triangle}(\Delta_{q}(B))|\geq\delta_{n}(A)+1\geq\bar{\delta}_{n}+1.\end{aligned}
\]
Therefore, we have
\[
\bar{\delta}_{n+1}\geq\bar{\delta}_{n}+1.
\]
In terms of prime-exponent vectors, $\Delta_{n}(A)$ lies in the hyperplane
$\text{\ensuremath{\epsilon_{q}(x)=0}}$, while $qA\sa(\Delta_{q}(B))$
forms a nonempty collection of ``antennas'' extending into the half-space
$\epsilon_{q}(x)\geq1$.
\end{enumerate}
Now we are ready to show that 
\[
\bar{\delta}_{n}=n\quad\text{for }n\leq7.
\]

Certainly, $\bar{\delta}_{1}=1$. With $v_{2}=2$ and $v_{3}=3$,
we get $\bar{\delta}_{2}=2$ and $\bar{\delta}_{3}=3$.

Next, for $n=4$, we have $v_{4}=3$. This gives a bound of at least
$3$. Now, the parity argument gives $\bar{\delta}_{4}=4$.

Next, for $n=5$, we have $v_{5}=4$, which is not enough to support
the goal. Prime antenna can be applied to get $\bar{\delta}_{5}\geq\bar{\delta}_{4}+1=5$.
Since $\bar{\delta}_{5}\leq5$, we see that $\bar{\delta}_{5}=5$.

At $n=6$, we have $v_{6}=5$ and so $\bar{\delta}_{6}\geq5$. Using
the parity argument, we conclude that $\bar{\delta}_{6}=6$.

Finally, we can apply prime antenna argument like above to get $\bar{\delta}_{7}=7$. 

Therefore, with the help of the geometric property of ${\cal P}_{n}$,
we have shown $\bar{\delta}_{n}=n$ for $n\leq7$. 

Note that $v_{8}=6$, and so $\bar{\delta}_{8}\geq6$. Neither the
parity argument nor the prime antenna argument yields the desired
bound $\bar{\delta}_{8}\geq8$. Thus, these simple arguments do not
suffice to establish the conjecture beyond $n=7$.

Even though the vertex bound in (\ref{eq:vertex_bound}) falls short
of the conjectured $n$, we note that the density of vertex counts
decays extremely slowly. Starting with $v_{10}/10=0.6$, the computed
ratio $v_{n}/n$ remains above $0.46$ through $n=1{,}000{,}000$,
which initially suggested that $v_{n}/n$ might have a positive lower
bound $d>0$. However, the asymptotic result proved later in this
article shows that $\lim_{n\to\infty}v_{n}/n=0$.

The sequence $(v_{1},v_{2},v_{3},\dots)$ was reported as \href{https://oeis.org/A335152}{OEIS A335152},
``Number of vertices in polytope representing the number $n$'',
in the Online Encyclopedia of Integer Sequences, and $v_{1},v_{2},\dots,v_{448}$
are listed in \cite[Appendix A]{LuDe}. The investigation of ${\cal V}_{n}$
leads us to another sequence $(u_{1},u_{2},u_{3},\dots)$ reported
as \href{https://oeis.org/A064047}{OEIS A064047}, ``Number of numbers
appearing only once in the $1$-to-$n$ multiplication table''. The
two sequences have identical entries up to $n=127$, but $v_{128}\not=u_{128}$.
In general, $v_{n}\leq u_{n}$ for all $n$.

In the following sections, we study the vertex sets ${\cal V}_{n}$,
and we organize the discussions into four main parts:

\begin{enumerate}
\item an exact rational characterization of $\Vn$ and the vertex-loss threshold
function $\mu(m)$, which describes when the exponent vector $m^{\expvec}$
ceases to be a vertex; 
\item a second threshold function $\mu_{2}(m)$ with a two-point constraint
and its relation to repeated entries in the $1$-to-$n$ multiplication
table;
\item a speed-up procedure which utilizes $\mu_{2}(m)$ for computing ${\cal V}_{n}$;
and
\item the proofs that the vertex counts and the unique-entry counts have
asymptotic density zero. 
\end{enumerate}

\section{Vertex characterization and the vertex-loss threshold}

For a finite subset $A$ of $\bR^{\ell}$, a point $x\in A$ is a
vertex of its convex hull $\text{conv}(A)$ exactly when it is not
in the convex hull of $A\setminus\{x\}$. Consequently, a exponent
vector $m^{\expvec}\in[n]^{\expvec}$ is not in ${\cal V}_{n}$ if
and only if there are $\lambda_{j}\geq0$, for $1\le j\le n$ and
$j\ne m$, such that 
\begin{align*}
 & m^{\expvec}={\textstyle \sum}_{\substack{1\le j\le n,\,j\ne m}
}\lambda_{j}j^{\expvec},\\
 & {\textstyle \sum}_{\substack{1\le j\le n,\,j\ne m}
}\lambda_{j}=1.
\end{align*}
In prime-exponent coordinates, these conditions are 
\begin{align*}
 & {\textstyle \sum}_{\substack{1\le j\le n,\,j\ne m}
}\lambda_{j}\epsilon_{p_{k}}(j)=\epsilon_{p_{k}}(m)\quad\text{for all }k,\\
 & {\textstyle \sum}_{\substack{1\le j\le n,\,j\ne m}
}\lambda_{j}=1,\\
 & \lambda_{j}\geq0\text{ for all }j.
\end{align*}

First of all, there are definite members in ${\cal V}_{n}$.
\begin{lem}
For every $n>1$, we have $1^{\expvec},n^{\expvec}\in{\cal V}_{n}$. 
\end{lem}

\begin{proof}
It is clear that $1^{\expvec}\in{\cal V}_{n}$. If $n^{\expvec}\not\in{\cal V}_{n}$,
then $n^{\expvec}$ is a convex combination of $j^{\expvec}$ for
$j<n$: 
\[
{\textstyle \sum}_{1\le j<n}\lambda_{j}=1\quad\text{and}\quad n^{\expvec}={\textstyle \sum}_{1\le j<n}\lambda_{j}j^{\expvec}.
\]
Equivalently, 
\[
n={\textstyle \prod}_{1\le j<n}j^{\lambda_{j}}.
\]
Since $\lambda_{j}\geq0$ for all $j$, from the AM-GM inequality,
we get 
\[
n={\textstyle \prod}_{1\leq j<n}j^{\lambda_{j}}\le{\textstyle \sum}_{1\leq j<n}\lambda_{j}j<{\textstyle \sum}_{1\leq j<n}\lambda_{j}n=({\textstyle \sum}_{1\leq j<n}\lambda_{j})n=n.
\]
This is a contradiction. 
\end{proof}

The natural way to find ${\cal V}_{n}$, $n=1,2,\dots$, is to go
inductively on $n$. As we have seen earlier that ${\cal V}_{1}=\{1^{\expvec}\}$,
${\cal V}_{2}=\{1^{\expvec},2^{\expvec}\}$, ${\cal V}_{3}=\{1^{\expvec},2^{\expvec},3^{\expvec}\}$,
$v_{4}=\{1^{\expvec},3^{\expvec},4^{\expvec}\}$, ${\cal V}_{5}=\{1^{\expvec},3^{\expvec},4^{\expvec},5^{\expvec}\}$,
${\cal V}_{6}=\{1^{\expvec},3^{\expvec},4^{\expvec},5^{\expvec},6^{\expvec}\}$,
${\cal V}_{7}=\{1^{\expvec},3^{\expvec},4^{\expvec},5^{\expvec},6^{\expvec},7^{\expvec}\}$,
${\cal V}_{8}=\{1^{\expvec},3^{\expvec},5^{\expvec},6^{\expvec},7^{\expvec},8^{\expvec}\}$,
${\cal V}_{9}=\{1^{\expvec},5^{\expvec},7^{\expvec},8^{\expvec},9^{\expvec}\}$,
etc. Observe that there are vertices in ${\cal V}_{s}$ but not in
${\cal V}_{t}$ with $s<t$. Actually, this is a general phenomenon.

Let $m>1$, and let $p$ be the smallest prime divisor of $m$. Then
$(m/p)^{\expvec},(pm)^{\expvec}\in[pm]^{\expvec}$. From $m^{2}=(m/p)\cdot(pm)$,
we get 
\[
m^{\expvec}={\textstyle \frac{1}{2}}((m/p)^{\expvec}+(pm)^{\expvec}),
\]
and so $m^{\expvec}$ cannot be a vertex of ${\cal P}_{pm}$, namely,
$m^{\expvec}\not\in{\cal V}_{pm}$. Therefore, if we consider ${\cal V}_{1},{\cal V}_{2},{\cal V}_{3},\dots$,
every vertex $m^{\expvec}\in{\cal V}_{n}$ will eventually cease to
be a vertex in some ${\cal P}_{n'}$, $n'>n$. What would be the least
$\bar{m}\in\mathbb{N}$ such that $m^{\expvec}\in{\cal V}_{\bar{m}-1}$
but $m^{\expvec}\not\in{\cal V}_{\bar{m}}$? That is, how to find
the \textit{vertex-loss threshold} $\bar{m}$ such that the vertex
position previously occupied by $m^{\expvec}$ is ``taken over''
by $\bar{m}^{\expvec}$ at stage $\bar{m}$?

Formally, for $m\geq2$ we define $W_{m}=\{n'\in\mathbb{N}\mid m<n'\text{ such that }m^{\expvec}\not\in{\cal V}_{n'}\}$.
Then $W_{m}\not=\varnothing$ since $pm\in W_{m}$. Set $\bar{m}=\min W_{m}$,
and we have $m<\bar{m}\leq pm$. Thus, we wish to find the smallest
$\bar{m}$ in 
\[
D_{m}=\{m+1,\dots,pm\}
\]
for which 
\begin{align*}
 & {\textstyle \sum}_{\substack{1\le j\le pm,\,j\ne m}
}\lambda_{j}\epsilon_{p_{k}}(j)=\epsilon_{p_{k}}(m)\quad\text{for all }k,\\
 & {\textstyle \sum}_{\substack{1\le j\le pm,\,j\ne m}
}\lambda_{j}=1,\\
 & \lambda_{j}\geq0\quad\text{for all }j.
\end{align*}

We can limit our search. Set 
\begin{align*}
S_{m} & =\{j\in\bN\mid j\not=m,\text{ }\text{every prime divisor of }j\text{ divides }m\}\\
 & =\{j\in\bN\mid j\not=m,\text{ }\forall\,k\text{ }(\epsilon_{p_{k}}(m)=0\Rightarrow\epsilon_{p_{k}}(j)=0)\}.
\end{align*}
The following result shows that $\bar{m}\in S_{m}$.
\begin{lem}
\label{lem:prime_constrains}Let $A$ be a nonempty finite subset
of $\bN$ such that $m\not\in A$. Suppose that $m^{\expvec}$ is
a convex combination
\[
m^{\expvec}={\textstyle \sum}_{j\in A}\lambda_{j}j^{\expvec},\quad{\textstyle \sum}_{\substack{j\in A}
}\lambda_{j}=1.
\]
If $j\in A$ and $\lambda_{j}>0$, then $j\in S_{m}$. Consequently,
$\bar{m}\in S_{m}$. 
\end{lem}

\begin{proof}
Let $q$ be a prime not dividing $m$. Thus $\epsilon_{q}(m)=0$.
Since $\epsilon_{q}(j)\geq0$ and $\lambda_{j}\geq0$ for all $j\in A$,
the identity 
\[
0=\epsilon_{q}(m)={\textstyle \sum}_{j\in A}\lambda_{j}\epsilon_{q}(j)
\]
forces 
\[
\epsilon_{q}(j)=0\quad\text{for all }j\in A\text{ with }\lambda_{j}>0,
\]
or 
\[
q\nmid j\quad\text{for all }j\in A\text{ with }\lambda_{j}>0.
\]
Applying this to each prime not dividing $m$ proves the assertion. 
\end{proof}

By Lemma $\ref{lem:prime_constrains}$, to determine $\bar{m}$, it
suffices to search among the elements in $D_{m}\cap S_{m}$, which
leads to the following exact feasibility problem.

Write the distinct prime divisors of $m$ as $q_{1},\ldots,q_{r}$.
For a candidate $d\in D_{m}\cap S_{m}$, it is enough to use the integers
$j\in S_{m}$ with $j\le d$, and check to see if there are nonnegative
coefficients satisfying 
\begin{equation}
\begin{cases}
{\textstyle \sum}_{\substack{j\in S_{m},\,j\le d}
}\lambda_{j}\epsilon_{q_{i}}(j)=\epsilon_{q_{i}}(m)\quad(1\le i\le r),\\
{\textstyle \sum}_{\substack{j\in S_{m},\,j\le d}
}\lambda_{j}=1.
\end{cases}\label{eq:bar_m}
\end{equation}
Equivalently, if we set 
\begin{align*}
b & =(1,\epsilon_{q_{1}}(m),\ldots,\epsilon_{q_{r}}(m)),\\
a_{j} & =(1,\epsilon_{q_{1}}(j),\ldots,\epsilon_{q_{r}}(j))\qquad(j\in S_{m},\,j\le d),
\end{align*}
then the test is the linear-feasibility problem 
\begin{equation}
\begin{cases}
{\textstyle \sum}_{\substack{j\in S_{m},\,j\le d}
}\lambda_{j}a_{j}=b,\\
\lambda_{j}\ge0.
\end{cases}\label{eq:feasible}
\end{equation}
Here, the first coordinate of this equation enforces that the coefficients
sum to $1$. 

Standard procedure of a phase-I simplex method solves (\ref{eq:feasible})
by adding artificial variables to obtain an initial feasible basis,
then minimizing the sum of those artificial variables. System (\ref{eq:feasible})
is feasible exactly when the minimum is zero, and a convex-combination
witness is provided when a solution is found. Since all data are integers,
exact rational arithmetic can be used throughout.

A binary search can be used to find $\bar{m}$ in $D_{m}\cap S_{m}$.
Let 
\[
d_{1}<d_{2}<\dots<d_{s}=pm
\]
be the elements of $D_{m}\cap S_{m}$ in increasing order, where $p$
is the smallest prime divisor of $m$. For each $i$, $1\leq i\leq s$,
define $F(i)=1$ if $m^{\expvec}$ is a convex combination of exponent
vectors of $j\in S_{m}$ with $j\leq d_{i}$, excluding $m$; otherwise,
set $F(i)=0$. Thus, $F(i)=1$ if and only if 
\[
m^{\expvec}\in\op{conv}(\{j^{\expvec}\mid j\in S_{m},\,j\leq d_{i},\,j\not=m\}).
\]
Suppose that $F(i)=1$. If $k>i$, then from
\[
\op{conv}(\{j^{\expvec}\mid j\in S_{m},\,j\leq d_{i},\,j\not=m\})\subseteq\op{conv}(\{j^{\expvec}\mid j\in S_{m},\,j\leq d_{k},\,j\not=m\}),
\]
we see that $F(k)=1$. Therefore, if $d_{i}=\bar{m}$, then $F(k)=0$
for all $k<i$ and $F(k)=1$ for all $k\geq i$. With $F(s)=1$, we
can find the least index $i$ for which $F(i)=1$ using binary search.
The corresponding candidate $d_{i}$ is exactly the smallest $d\in D_{m}\cap S_{m}$
for which $m^{\expvec}$ is not a vertex of ${\cal P}_{d}$, and so
we find that the vertex-loss threshold $\bar{m}=d_{i}$.

When we walk through ${\cal P}_{1},{\cal P}_{2},{\cal P}_{3},\dots$,
the vertex sets ${\cal V}_{1},{\cal V}_{2},{\cal V}_{3},\dots$ change
along the way. First, ${\cal V}_{1}=\{1^{\expvec}\}$. At a stage
$n>1$, $n^{\expvec}$ is added to ${\cal V}_{n-1}$, and every $m^{\expvec}$
in ${\cal V}_{n-1}$ with $\bar{m}=n$ is removed. The result is ${\cal V}_{n}$.
Therefore, we have the following vertex-loss threshold characterization
for the vertex sets. For a clear description, we define $\bar{1}=\infty$. 
\begin{prop}
For $n\in\bN$, we have 
\[
{\cal V}_{n}=\{m^{\expvec}\mid m\in[n]\text{ such that }\bar{m}>n\}.
\]
\end{prop}

Now, the tasks of computing the vertex sets ${\cal V}_{n}$ and the
sequence $(v_{1},\ldots,v_{n})$ of vertex counts when $n$ is given
rely on the vertex-loss threshold function 
\[
\mu:\mathbb{N}_{\geq2}\to\mathbb{N};m\mapsto\bar{m}
\]
 and its inverse relation $\tau=\mu^{-1}$: 
\[
\tau(k)=\{m\in\mathbb{N}\mid\bar{m}=k\},\quad k>1.
\]

Here, the inverse relation $\tau$ groups together all labels having
the same vertex-loss threshold. Thus, for $k>1$, the $\tau$-set
$\tau(k)$ consists of precisely those positive integers $m<k$ such
that $m^{\expvec}$ ceases to be a vertex when $k^{\expvec}$ enters
the polytope ${\cal P}_{k}$ at stage $k$. Concretely, when we pass
from ${\cal V}_{k-1}$ to ${\cal V}_{k}$, the exponent vectors $m^{\expvec}$
with $m\in\tau(k)$ are removed, while $k^{\expvec}$ itself is added.
The set $\tau(k)$ may be empty. For instance, $\tau(7)=\varnothing$,
which means that $7^{\expvec}$ does not replace any $m^{\expvec}$
with $2\leq m<7$. The nonempty $\tau(k)$ for $k\leq32$ are: 
\begin{align*}
\tau(4) & =\{2\}, & \tau(8) & =\{4\}, & \tau(9) & =\{3,6\},\\
\tau(16) & =\{8,12\}, & \tau(20) & =\{10\}, & \tau(25) & =\{5,15,20\},\\
\tau(27) & =\{9,18\}, & \tau(28) & =\{14\}, & \tau(32) & =\{16,24\}.
\end{align*}

For fixed $n$, the values $\bar{2}=\mu(2)$, $\dots$, $\bar{n}=\mu(n)$
are collected into $\tau$-sets $\tau(2)$, $\dots$, $\tau(\ell)$,
where $\ell=\max\{\bar{2},\ldots,\bar{n}\}$. Since only the $n$
values $\mu(2)$, $\ldots$, $\mu(n)$ are being distributed, at most
$n$ of the $\ell$ $\tau$-sets are nonempty. For example, when $n=97$
we have $\ell=\mu(97)=9409$, with exactly $67$ of the sets $\tau(2)$,
$\tau(3)$, $\dots$, $\tau(9409)$ nonempty. To compute ${\cal V}_{n}$,
the relevant data are precisely the nonempty sets $\tau(k)$ with
$2\leq k\leq n$, as they encode the replacement instructions on elements
of $[n]^{\expvec}$. To store every $\tau(k)$ for $2\leq k\leq\ell$
is impractical, since even empty entries consume memory. Thus, we
adopt a cut-off principle to retain only the sets $\tau(k)$ with
$k\leq n$ and discard the rest.

Certainly, ${\cal V}_{1}=\{1^{\expvec}\}$. To get ${\cal V}_{n}$
for $n>1$, we first compute $\bar{m}$ for $m=2,3,\dots,n$. When
$\bar{m}\leq n$, $m$ is added to $\tau(\bar{m})$, else it is ignored.
After it is done, we start from $m=1$ by setting ${\cal V}={\cal V}_{1}$,
and we record $v_{1}=|{\cal V}|=1$. Then we move on to $m=2$. First,
we add $2^{\expvec}$ to ${\cal V}$, and check $\tau(2)$. Since
$\tau(2)$ is empty, nothing in ${\cal V}$ needs to be removed. We
also record $v_{2}=|{\cal V}|=2$. For $m=3$, $\tau(3)$ is empty
as well. So ${\cal V}=\{1^{\expvec},2^{\expvec},3^{\expvec}\}$ at
this stage and $v_{3}=3$. For $m=4$, we first add $4^{\expvec}$
to ${\cal V}$, then check $\tau(4)$. Since $\tau(4)=\{2\}$, we
remove $2^{\expvec}$ from ${\cal V}$ to get ${\cal V}=\{1^{\expvec},3^{\expvec},4^{\expvec}\}$
and $v_{4}=3$. Such process continues until we reach $m=n$. More
generally, for $m>4$, once ${\cal V}$ has been settled for $m-1$
and $v_{m-1}$ has been recorded, then we add $m^{\expvec}$ to ${\cal V}$,
and remove $k^{\expvec}$ from ${\cal V}$ for every $k\in\tau(m)$,
if it is nonempty, and record $v_{m}=v_{m-1}+1-|\tau(m)|$. At stage
$m=n$, after adding $n^{\expvec}$ and removing $k^{\expvec}$ ($k\in\tau(n)$),
we obtain ${\cal V}_{n}$ as well as $v_{n}=v_{n-1}+1-|\tau(n)|$.

Due to the cut-off principle, the information of the $\tau$-sets
we obtained for computing ${\cal V}_{n}$ cannot be used for computing
${\cal V}_{n+1}$. Thus, computing ${\cal V}_{n+1}$ requires recomputing
$\tau(m)$ for $m=1,2,\dots,n+1$. Also, the time consuming part of
the above process is in computing the threshold $\mu(m)$.

A GAP \cite{GAP2025} program is presented in the Appendix based on
the above discussions. It has functions for the computation of $\mu(m)=\bar{m}$
($m>1$). It also contains a function for computing those labels of
the vertices in ${\cal V}_{n}$ and $(v_{1},v_{2},\dots,v_{n})$.
This function employs a speed-up strategy outlined in Section~\ref{sec:speed-up},
whose key ingredient is the two-point threshold to be discussed in
the next section.

\section{Two-point threshold and the $1$-to-$n$ multiplication table}

For $m>1$, the vertex-loss threshold $\mu(m)=\bar{m}$ for $m$ allows
a convex-combination witness involving any number of exponent vectors
as described in (\ref{eq:bar_m}). We now consider a more restrictive
kind of witness, supported on only two exponent vectors. 

Recall that, for the smallest prime divisor $p$ of $m$, $m^{\expvec}=\frac{1}{2}(m/p)^{\expvec}+\frac{1}{2}(pm)^{\expvec}$,
where $m/p\in S_{m}$, $m/p<m$, and $pm\in D_{m}\cap S_{m}$. This
provides a two-point witness for $m^{\expvec}$. We therefore define
the two-point threshold $\mu_{2}(m)$ for $m>1$ by 
\begin{alignat}{1}
\mu_{2}(m)=\min\{d\in D_{m}\cap S_{m}\mid\exists & \,j\in S_{m},\,\gamma\in(0,1)\text{ such that }\nonumber \\
 & j<m\text{ and }m^{\expvec}=(1-\gamma)j^{\expvec}+\gamma d^{\expvec}\}.\label{eq:2-poin}
\end{alignat}

Since a two-point witness is also a convex-combination witness, this
is a restricted version of the original $\mu(m)$ with $\mu(m)\le\mu_{2}(m)$.
In particular, if $\mu_{2}(m)\leq n$, then $\mu(m)\leq n$, and so
$m^{\expvec}$ is not in ${\cal V}_{n}$. In this case, $m^{\expvec}$
is on the line segment joining two distinct points $j^{\expvec},d^{\expvec}\in[n]^{\expvec}$.
Since the failure of being a vertex could require three or more points,
the inequality may be strict. For example, the first disagreement
occurs at $m=120$, where $\mu_{2}(120)=144$ while $\mu(120)=128$
with $\frac{1}{3}108^{\expvec}+\frac{1}{3}125^{\expvec}+\frac{1}{3}128^{\expvec}$
as a vector-loss witness for $120^{\expvec}$.

For $n\in\bN$, as an analogy to ${\cal V}_{n}$ using $\mu(m)$,
we define ${\cal U}_{n}$ using $\mu_{2}(m)$ with $\mu_{2}(1)=\infty$:
\[
{\cal U}_{n}=\{m^{\expvec}\mid m\in[n]\text{ such that }\mu_{2}(m)>n\}.
\]
We have ${\cal V}_{n}\subseteq{\cal U}_{n}$ for all $n\in\mathbb{N}$.
Also, set $u_{n}=|{\cal U}_{n}|$ for $n\in\bN$.

We note that compared with the linear feasibility conditions (\ref{eq:feasible})
defining $\mu(m)$, the two-point constraint (\ref{eq:2-poin}) defining
$\mu_{2}(m)$ offers little computational advantage when using the
simplex method, since binary search, which works for $\mu(m)$, is
no longer applicable. Although a simple direct method could be employed,
checking every candidate in $D_{m}\cap\cS_{m}$ becomes time-consuming
when $m$ is large.

It turns out that $\mu_{2}(m)$ admits an arithmetic characterization,
which also leads to the integer sequence \href{https://oeis.org/A064047}{OEIS A064047},
``Number of numbers appearing only once in the $1$-to-$n$ multiplication
table''. Furthermore, this characterization yields a much faster
algorithm for computing $\mu_{2}(m)$. In turn, as we will see in
the next section, this allows us to speed up the computation of the
vertex set ${\cal V}_{n}$ and the sequence of vertex counts $(v_{1},v_{2},\dots,v_{n})$
for any given $n>1$.

First, we replace the condition of lying on a line segment by an equivalent
midpoint condition. 
\begin{lem}
\label{lem:midpoint}Let $m\in[n]$, $m>1$. The following statements
are equivalent: 
\begin{enumerate}
\item $m^{\expvec}$ is on a line segment joining two distinct points $j^{\expvec},d^{\expvec}\in[n]^{\expvec}$. 
\item $m^{\expvec}$ is the midpoint of some line segment joining two distinct
points $a^{\expvec},b^{\expvec}\in[n]^{\expvec}$. 
\end{enumerate}
\end{lem}

\begin{proof}
Suppose first that there are $j,d\in[n]$, $j\not=d$, such that 
\[
m^{\expvec}=(1-\gamma)j^{\expvec}+\gamma d^{\expvec}=j^{\expvec}+\gamma(d^{\expvec}-j^{\expvec}),
\]
for some $\gamma$ with $0<\gamma<1$. Since all points involved are
integer lattice points, $\gamma$ is rational. Write $\gamma=\alpha/\beta$
with $\alpha,\beta\in\mathbb{N}$, $\alpha<\beta$, and $\gcd(\alpha,\beta)=1$.
Then the integrality of coordinates forces $\beta$ to divide each
difference $d_{i}-j_{i}$, where $d_{i}=\epsilon_{p_{i}}(d)$ and
$j_{i}=\epsilon_{p_{i}}(j)$, $i=1,2,\dots$. Hence 
\[
\big(1-{\textstyle \frac{\ell}{\beta}}\big)j^{\expvec}+{\textstyle \frac{\ell}{\beta}}d^{\expvec}=j^{\expvec}+{\textstyle \frac{\ell}{\beta}}(d^{\expvec}-j^{\expvec})\in[n]^{\expvec},\quad0\leq\ell\leq\beta.
\]
Defining 
\[
a^{\expvec}={\textstyle \big(1-{\textstyle \frac{\alpha-1}{\beta}}\big)}j^{\text{\ensuremath{\expvec}}}+{\textstyle \frac{\alpha-1}{\beta}}d^{\text{\ensuremath{\expvec}}},\qquad b^{\text{\ensuremath{\expvec}}}=\big(1-{\textstyle \frac{\alpha+1}{\beta}}\big)j^{\text{\ensuremath{\expvec}}}+{\textstyle \frac{\alpha+1}{\beta}}d^{\text{\ensuremath{\expvec}}},
\]
we obtain $a^{\expvec},b^{\expvec}\in[n]^{\expvec}$ and $m^{\expvec}=\tfrac{1}{2}\big(a^{\expvec}+b^{\expvec}\big)$.
Thus, $m^{\expvec}$ is the midpoint of two distinct elements of $[n]^{\expvec}$.
The converse is obvious. 
\end{proof}

\begin{cor}
Let $m\in[n]$, $m>1$. Then $\mu_{2}(m)>n$ if and only if $m^{2}\neq ab$
for all distinct $a,b\in[n]$. 
\end{cor}

\begin{proof}
Suppose that $m^{2}=ab$ for some $a,b\in[n]$ with $a<b$. Then $m^{\expvec}=\frac{1}{2}(a^{\expvec}+b^{\expvec})$,
which is a two-point witness for $m^{\expvec}$ with $a<m<b$. The
definition of $\mu_{2}(m)$ implies that $\mu_{2}(m)\leq b\leq n$.

Conversely, suppose that $m^{2}\neq ab$ for all distinct $a,b\in[n]$.
Assume $\mu_{2}(m)\leq n$. Then there is some $j\in S_{m}$ with
$j<m<d=\mu_{2}(m)\leq n$ such that $m^{\expvec}=(1-\gamma)j^{\expvec}+\gamma d^{\expvec}$.
By Lemma~\ref{lem:midpoint}, there exist some distinct $a,b\in[n]$
such that $m^{2}=ab$, a contradiction. Therefore, $\mu_{2}(m)>n$. 
\end{proof}

With the corollary, we have an arithmetic characterization of ${\cal U}_{n}$. 
\begin{prop}
\label{prop:U_n}For $n\in\bN$, we have 
\begin{align*}
{\cal U}_{n} & =\{m^{\expvec}\mid m\in[n]\text{ and }m^{2}\neq ab\text{ for any distinct pair }a,b\in[n]\}.
\end{align*}
\end{prop}

This arithmetic characterization allows us to connect the vectors
in ${\cal U}_{n}$ with the unique appearance in the $1\text{-to-}n$
multiplication table.

Consider the $1\text{-to-}n$ multiplication table ${\cal M}_{n}$
for $[n]$: 
\[
{\cal M}_{n}=(c_{i,j}),\quad c_{i,j}=i\cdot j.
\]
Let $\hat{U}_{n}$ be the set of entries in ${\cal M}_{n}$ that occur
exactly once, namely, 
\[
\hat{U}_{n}=\{c_{i,j}\in{\cal M}_{n}\mid c_{i,j}\not=c_{s,t}\text{ if }(s,t)\not=(i,j)\}.
\]
Since $c_{i,j}=c_{j,i}$, every unique entry must be a square, so
\[
\hat{U}_{n}\subseteq\{1^{2},2^{2},\dots,n^{2}\}.
\]

Define 
\[
U_{n}=\{m\in[n]\mid m^{2}\in\hat{U}_{n}\},
\]
and we have $|U_{n}|=|\hat{U}_{n}|$. Now, for $m\in[n]$, $m\not\in U_{n}$
if and only if $m^{2}\not\in\hat{U}_{n}$. This means that $m^{2}=c_{m,m}=c_{s,t}$
for some $s\neq t$, or $m^{2}=st$ for some $s\neq t$. Hence 
\[
U_{n}=\{m\in[n]\mid m^{2}\neq st\text{ for all distinct }s,t\in[n]\},
\]
or equivalently, by Proposition~\ref{prop:U_n}, 
\[
U_{n}=\{m\in[n]\mid m^{\expvec}\in{\cal U}_{n}\}.
\]
Therefore, $|{\cal U}_{n}|=|U_{n}|$ and we have the following result. 
\begin{thm}
For $n\in\mathbb{N}$, the cardinality of ${\cal U}_{n}$ is equal
to the number of unique entries in the $1\text{-to-}n$ multiplication
table. In other words, 
\[
u_{n}=|\hat{U}_{n}|.
\]
Consequently, the sequence $(u_{1},u_{2},u_{3},\dots)$ coincides
with \href{https://oeis.org/A064047}{OEIS A064047}, ``Number of
numbers appearing only once in the $1$-to-$n$ multiplication table.''
Moreover, $v_{n}\leq u_{n}$ for all $n\in\bN$. 
\end{thm}

The arithmetic characterization also gives a fast algorithm to compute
$\mu_{2}(m)$ for any given $m>1$. By Proposition~\ref{prop:U_n},
$m^{\expvec}\not\in{\cal U}_{n}$ if and only if there are $s,t\in\mathbb{N}$,
$s<m<t\leq n$, such that $m^{2}=st$. Therefore, 
\[
\mu_{2}(m)=\min\{t\in\mathbb{N}\mid\exists\,s\in\mathbb{N},\text{ }s<m<t\text{ and }m^{2}=st\},
\]
and there is some $s_{0}\in\mathbb{N}$ such that $m^{2}=\mu_{2}(m)s_{0}$.
Write $\frac{m}{\mu_{2}(m)}=\frac{a}{b}$ in lowest terms with $a,b\in\mathbb{N}$
and $\gcd(a,b)=1$. Then $\mu_{2}(m)=\frac{bm}{a}$ and $s_{0}=\frac{am}{b}$.
Both are integers, so $a\mid m$ and $b\mid m$. Thus we obtain the
explicit formula 
\begin{equation}
\mu_{2}(m)=m\cdot\min\{{\textstyle \frac{b}{a}}\mid a,b\text{ divide }m,\text{ }a<b\text{ and }\gcd(a,b)=1\}.\label{eq:mu2}
\end{equation}
When $m=p^{k}$, $p$ a prime, this reduces to the simple relation
$\mu_{2}(m)=pm$. An efficient procedure for computing $\mu_{2}(m)$
is given in Algorithm~\ref{alg:mu2}. 
\begin{algorithm}
\raggedright 
\begin{lyxcode}
{\footnotesize Input:~Integer~\sansmath~$m>1$}{\footnotesize\par}

{\footnotesize Output:~The~smallest~integer~\sansmath~$\mu_{2}(m)$~such~that~\sansmath~$m^{\expvec}\not\in{\cal U}_{\mu_{2}(m)}$\bigskip{}
~}{\footnotesize\par}

{\footnotesize Step~1.~If~\sansmath$\text{\ensuremath{m=p^{k}}}$~for~some~prime~\sansmath$p$:~return~\sansmath$\text{\ensuremath{\mu_{2}(m)=p\cdot m}}$.}{\footnotesize\par}

{\footnotesize Step~2.~Otherwise:}{\footnotesize\par}
\begin{lyxcode}
{\footnotesize ~~~(a)~List~all~divisors~of~\sansmath$m$.}{\footnotesize\par}

{\footnotesize ~~~(b)~For~each~pair~\sansmath$\text{\ensuremath{(a,b)}}$~of~divisors~with~\sansmath$\text{\ensuremath{a<b}}$:}{\footnotesize\par}
\begin{lyxcode}
{\footnotesize ~~~If~gcd\sansmath$\text{\ensuremath{(a,b)=1}}$:}{\footnotesize\par}

{\footnotesize ~~~~~-~Compute~\sansmath$\text{\ensuremath{\text{ratio}=b/a}}$.}{\footnotesize\par}

{\footnotesize ~~~~~-~Keep~track~of~the~smallest~such~ratio.}{\footnotesize\par}
\end{lyxcode}
{\footnotesize ~~~(c)~Return~\sansmath$\text{\ensuremath{\mu_{2}(m)=m\cdot\text{the smallest ratio}}}$.}{\footnotesize\par}
\end{lyxcode}
\end{lyxcode}
\caption{Finding $\mu_{2}(m)$}\label{alg:mu2}
\end{algorithm}

We also include a GAP function in the Appendix to compute $\mu_{2}(m)$
for $\text{\ensuremath{m\geq1}}$ based on Algorithm~\ref{alg:mu2}.
Using the inverse relation $\tau_{2}$ of $\mu_{2}$, the same cut-off
principle we used for computing ${\cal V}_{n}$ transforms the sparse
distribution of nonempty $\tau_{2}$-sets into computational efficiency.
In practice, the cut-off implementation of Algorithm~\ref{alg:mu2}
in GAP have successfully computed both ${\cal U}_{n}$ and the full
sequence $(u_{1},u_{2},\dots,u_{n})$ for $n=400,000,000$ in less
than $19$ hours on a Windows~11 desktop computer with Intel Core
i7-12700K processor and 32.0 GB of memory.

\section{Computing ${\cal V}_{n}$ using the two-point threshold}\label{sec:speed-up}

Let $n>1$. We now briefly explain how $\mu_{2}$ can be used to speed
up the computation of ${\cal V}_{n}$ and $(v_{1},v_{2},\dots,n)$.
Recall that 
\[
{\cal V}_{n}=\{m^{\expvec}\mid m\in[n],\,\mu(m)>n\}.
\]
For $m\in[n]$, the task is to determine whether $m$ is in ${\cal V}_{n}$
or not. We only need to care about $m>1$.

For $d\in[n]$, we say that ``$d$ is feasible'' if there are nonnegative
coefficients $\lambda_{j}$ ($j\in S_{m}$, $j\le d$), satisfying
${\textstyle \sum}_{\substack{j\in S_{m},\,j\le d}
}\lambda_{j}=1$ such that ${\textstyle \sum}_{\substack{j\in S_{m},\,j\le d}
}\lambda_{j}\epsilon_{q}(j)=\epsilon_{q}(m)$ for all prime divisor $q$ of $m$. Otherwise, we say that ``$d$
is not feasible''. Note that 
\[
d\text{ is feasible}\quad\Longleftrightarrow\quad\mu(m)\leq d.
\]
We also recall that $\mu(m)\in S_{m}$.

Set $t=\mu_{2}(m)$. Either $t>n$ or $t\leq n$.

Suppose that $t>n$. We test the feasibility of $n$. If $n$ is not
feasible, then $\mu(m)>n$, and so $m^{\expvec}\in{\cal V}_{n}$.
If $n$ is feasible, then $\mu(m)\leq n$, and we do a binary search
for $\mu(m)$ in $[m+1,n]\cap S_{m}$.

Suppose that $t\leq n$. We test the feasibility of $t-1$. If $t-1$
is not feasible, then $\mu(m)\geq t$. Since $t$ is guaranteed to
be feasible by the two-point witness, we conclude that $\mu(m)=t$.
If $t-1$ is feasible, then $\mu(m)\leq t-1$, and so we do a binary
search for $\mu(m)$ in $[m+1,t-1]\cap S_{m}$.

The use of $\mu_{2}(m)$ eliminates many unnecessary feasibility tests.
In most cases, a single feasibility test suffices. Thus the computation
can be sped up significantly. For example, without speed-up, computing
${\cal V}_{10,000}$ takes about $3$ and half hours, and with speed-up,
less than $40$ seconds. Also, with speed-up, it takes about $39$
hours to get ${\cal V}_{1,000,000}$ on the same desktop computer
we used for computing ${\cal U}_{n}$. Without speed-up, this is impossible.

\section{Asymptotic density}

In this section, we show that the limit of $u_{n}/n$ is $0$ when
$n$ tends to infinity. Since $v_{n}\leq u_{n}$ for all $n$, we
have that the limit of $v_{n}/n$ is $0$ when $n$ goes to infinity
as well.

The key ingredient in our analysis is the divisor-pair theorem of
Maier and Tenenbaum \cite{MaTe84}, originally conjectured by Erdős
and later refined with Hall \cite{ErHa79}, which asserts that \textit{for
any fixed $c>1$ the sequence of integers having a pair of divisors
$d$, $d'$ satisfying $d<d'<cd$ has asymptotic density $1$.} 
\begin{thm}
\label{thm:4}With notation as above, 
\[
\lim_{n\to\infty}u_{n}/n=0,
\]
and consequently, 
\[
\lim_{n\to\infty}v_{n}/n=0.
\]
\end{thm}

\begin{proof}
By the arithmetic characterization, for $m\in[n]$, 
\[
m^{\expvec}\in{\cal U}_{n}\quad\Longleftrightarrow\quad m^{2}\neq ab\text{ for every distinct }a,b\in[n].
\]
Set
\begin{align*}
B_{n} & =\{m\in[n]\mid m^{\expvec}\not\in{\cal U}_{n}\}\\
 & =\{m\in[n]\mid m^{2}=st\text{ for some distinct }s,t\in[n]\}.
\end{align*}
Then $u_{n}=|[n]\setminus B_{n}|=n-|B_{n}|$.

We note that\footnote{The statement (\ref{eq:Bn}) appears as a comment by Robert Israel
in OEIS A064047.} 
\begin{equation}
m\in B_{n}\quad\Longleftrightarrow\quad\exists\,t\;(m<t\le n\text{ and }t\mid m^{2}).\label{eq:Bn}
\end{equation}
Indeed, if $m^{2}=st$ for distinct $s,t\in[n]$, then one of $s,t$
exceeds $m$ and is at most $n$. Conversely, if there is some $t$
with $m<t\le n$ and $t$ divides $m^{2}$, then $s=\frac{m^{2}}{t}<m$.
Thus, $s$ and $t$ are distinct and $m^{2}=st$.

Fix $0<\epsilon<1$. Consider the subset $B_{n,\epsilon}$ of $B_{n}$
given by
\begin{align*}
B_{n,\epsilon} & =B_{n}\cap\{1,2,...,\lfloor(1-{\textstyle \frac{\epsilon}{2}})n\rfloor\}\\
 & =\{m\mid1\leq m\leq(1-{\textstyle \frac{\epsilon}{2}})n,\text{ }\exists\,t\text{ }(m<t\leq n\text{ and }t\mid m^{2})\}.
\end{align*}
Then
\[
U_{n}\subseteq[n]\setminus B_{n,\epsilon}.
\]
Now, we can apply the divisor\nobreakdash-pair theorem of Maier and
Tenenbaum with $c=1+\frac{\epsilon}{2}$, and get that, for sufficiently
large $n$, at least a $1-\frac{\epsilon}{2}$ proportion of integers
$m$ in the set $\{1,2,...,\lfloor(1-\frac{\epsilon}{2})n\rfloor\}$
have a pair of divisors $d$, $d'$ satisfying $d<d'<cd$. For such
an $m$, set $t=\frac{d'm}{d}$, which is an integer greater than
$m$. From $\frac{m^{2}}{t}=\frac{dm}{d'}$ and $d'\mid m$, we have
$t\mid m^{2}$. Furthermore, with $\frac{d'}{d}<c$ and $m\leq(1-\frac{\epsilon}{2})n$,
we get
\[
t<cm\leq(1+{\textstyle \frac{\epsilon}{2}})(1-{\textstyle \frac{\epsilon}{2}})n=(1-{\textstyle \frac{\epsilon^{2}}{4}})n<n.
\]
Thus $m\in B_{n,\epsilon}$. Consequently, 
\begin{align*}
|B_{n,\epsilon}| & \geq(1-{\textstyle \frac{\epsilon}{2}})\lfloor(1-{\textstyle \frac{\epsilon}{2}})n\rfloor>(1-{\textstyle \frac{\epsilon}{2}})((1-{\textstyle \frac{\epsilon}{2}})n-1)\\
 & =(1-{\textstyle \frac{\epsilon}{2}})^{2}n-(1-{\textstyle \frac{\epsilon}{2}})=(1-\epsilon)n+{\textstyle \frac{\epsilon^{2}n}{4}}-(1-{\textstyle \frac{\epsilon}{2}}).
\end{align*}
For sufficiently large $n$, we have ${\textstyle \frac{\epsilon^{2}n}{4}}>1-{\textstyle \frac{\epsilon}{2}}$,
and hence
\[
|B_{n,\epsilon}|>(1-\epsilon)n.
\]
Therefore, 
\[
\frac{u_{n}}{n}=1-\frac{|B_{n}|}{n}\le1-\frac{|B_{n,\epsilon}|}{n}<\epsilon.
\]
Since $\epsilon$ is arbitrary, we get 
\[
\lim_{n\to\infty}u_{n}/n=0.
\]

Finally, ${\cal V}_{n}\subseteq{\cal U}_{n}$, so $v_{n}=|{\cal V}_{n}|\le|{\cal U}_{n}|=u_{n}$.
Thus 
\[
\lim_{n\to\infty}v_{n}/n=0
\]
as well. 
\end{proof}

\section*{Implementation note}

The computations described in this paper are implemented in GAP \cite{GAP2025}.
The complete executable source is provided in \texttt{Polytopes.g}
and reproduced in the Appendix. Exact rational arithmetic is used
throughout the feasibility tests, so boundary cases are not affected
by floating-point tolerances.

\section*{Appendix}

The complete source code is in \texttt{Polytopes.g} and in Listing~\ref{lst:gap-source}.
Load it in GAP with \texttt{Read("Polytopes.g");}. Its public functions
are: 
\begin{itemize}
\item \texttt{mu(m, uB)} returns a record with fields \texttt{m\_bar} (the
vertex-loss threshold~$\bar{m}$) and \texttt{witness} (for a convex-combination
witness for $\bar{m}^{\expvec}$). The search is restricted within
the upper bound \texttt{uB} for the speed-up purpose. See Section~\ref{sec:speed-up}.
\item \texttt{mu2(m)} returns the two-point threshold; it returns \texttt{fail}
for $m=1$, which is for programming purpose.
\item \texttt{Corners(n)} returns a record with fields \texttt{Vn} (the
vertex labels) and \texttt{vC} (the vertex count sequence $(v_{1},\dots,v_{n})$). 
\end{itemize}
For example: \bgroup\inputencoding{latin9}
\begin{lstlisting}[language=GAP,basicstyle={\footnotesize},showstringspaces=false,tabsize=4]
gap> r:= mu(120, 140);
rec( m_bar := 128,
     witness := [ [ 108, 1/3 ], [ 125, 1/3 ], [ 128, 1/3 ] ] )
gap> r.m_bar;
128
gap> mu2(120);
144
gap> C:= Corners(30);;
gap> C.Vn; # V_{30}
[ 1, 7, 11, 13, 16, 17, 19, 21, 22, 23, 24, 25, 26, 27, 28, 29, 30 ]
gap> Size(C.Vn);
17
gap> C.vC{[20..30]}; # [ v_{20}, ..., v_{30} ]
[ 13, 14, 15, 16, 17, 15, 16, 15, 15, 16, 17 ]
\end{lstlisting}
\leavevmode\egroup{}

{\footnotesize
\begin{lstlisting}[language=GAP,numbers=left,caption={Complete GAP implementation},label={lst:gap-source}]
# GAP 4.15.1 source for computing the thresholds and vertex sets
# in Polytopes.tex.
#
# Load with: Read("Polytopes.g");
#
# Public functions:
#   mu(m, uB)          vertex-loss threshold and a rational witness;
#                      a guaranteed bound is p*m.
#   mu2(m)             two-point threshold; return fail when m = 1.
#   Corners(n)         vertex labels and the counts v_1,...,v_n.

# ----------------------------
# Prime-exponent utilities
# ----------------------------

# Return all positive integers <= limit whose prime factors
# lie in primes.
SNumbers:= function(primes, limit)
  local values, i, x, y, L;
  # Starting with 1, multiply each number found so far by each
  # allowed prime. The list grows until no new numbers <= limit
  # are found.
  values:= [1];
  i:= 1;
  while i <= Length(values) do
    x:= values[i];
    L:= x * primes;
    L:= Filtered(L, y -> y <= limit and Position(values, y) = fail);
    values:= Union(values, L);
    i:= i + 1;
  od;
  Sort(values);
  return values;
end;

# Return the prime-exponent vector of c on the supplied
# prime coordinates.
ExpVec:= function(c, primes)
  local V, x, p, e, P, E, L;

  if c = 1 then
    return(primes*0);
  fi;

  L:= Collected(FactorsInt(c));
  P:= List(L, x -> x[1]);
  E:= List(L, x -> x[2]);

  # Checks if c has no prime factors outside the supplied list.
  if not(ForAll(P, x -> x in primes)) then
        Error("number has a prime factor outside the supplied primes");
  fi;

  V:= [];
  for p in primes do
    e:= Position(P, p);
    if e <> fail then
      Add(V, E[e]);
    else
      Add(V, 0);
    fi;
  od;
  return V;
end;

# ----------------------------
# Exact rational linear feasibility
# ----------------------------

# Solve 
#
#    target = sum_i lambda_i * vectors[i] with lambda_i >= 0.
#
# Each vector starts with 1, so that coordinate also enforces
# sum_i lambda_i = 1.
FindConvexCombination:= function(target, vectors)
  local rows, vars, dim, tableau, rhs, basis,
    costs, reduced, reducedCost, entering, possible, leaving,
    ratio, bestRatio, i, j, r, objective, solution, pivot,
    multiplier, newRow;

  rows:= Length(target);
  vars:= Length(vectors);
  dim:= vars + rows;
  
  # Build the constraint tableau. 
  # The first columns correspond to the candidate vectors; 
  # the extra identity-matrix columns are artificial variables
  # used to start the simplex method.
  tableau:= [];
  for i in [1..rows] do
    newRow:= List(vectors, v -> v[i]);
    for r in [1..rows] do
      if i = r then
        Add(newRow, 1);
      else
        Add(newRow, 0);
      fi;
    od;
    Add(tableau, newRow);
  od;
  
  # Right-hand side of the equations and initial
  # artificial-variable basis.
  rhs:= List(target, x -> x);
  basis:= [vars + 1 .. vars + rows];
  while true do
    # Original variables have cost 0; 
    # artificial variables have cost 1.
    costs:= Concatenation(
      List([1..vars], j -> 0),
      List([1..rows], i -> 1)
    );
    
    # Compute reduced costs for the current basis.
    reduced:= [];
    for j in [1..dim] do
      reducedCost:= costs[j];
      for i in [1..rows] do
        reducedCost:= reducedCost
          - costs[basis[i]] * tableau[i][j];
      od;
      Add(reduced, reducedCost);
    od;
    
    # Choose the first variable with negative reduced cost. 
    # (Bland's rule) If none exists, the current basis is
    # optimal for phase I.
    entering:= fail;
    for j in [1..dim] do
      if reduced[j] < 0 then
        entering:= j;
        break;
      fi;
    od;
    if entering = fail then
      # The objective is the sum of the artificial variables.
      objective:= 0;
      for i in [1..rows] do
        objective:= objective + costs[basis[i]] * rhs[i];
      od;
      
      # A positive minimum means the original equations
      # are infeasible.
      if objective <> 0 then
        return fail;
       fi;
       
      # Extract the values of the original variables from
      # the basis.
      solution:= List([1..vars], j -> 0);
      for i in [1..rows] do
        if basis[i] <= vars then
          solution[basis[i]]:= rhs[i];
        fi;
      od;
      return solution;
    fi;
    
    # The ratio test determines which basic variable
    # leaves the basis.
    possible:= Filtered(
      [1..rows],
        i -> tableau[i][entering] > 0
    );
    if Length(possible) = 0 then
      Error("unexpected unbounded phase-I problem");
    fi;
    
    # Select the smallest nonnegative ratio. 
    # Break ties by basis index (Bland's anti-cycling rule).
    leaving:= possible[1];
    bestRatio:= rhs[leaving] / tableau[leaving][entering];
    for i in possible do
      ratio:= rhs[i] / tableau[i][entering];
      if ratio < bestRatio or
          (ratio = bestRatio and basis[i] < basis[leaving]) then
        leaving:= i;
        bestRatio:= ratio;
      fi;
    od;
    
    # Pivot
    pivot:= tableau[leaving][entering];
    tableau[leaving]:=
      List(tableau[leaving], x -> x / pivot);
    rhs[leaving]:= rhs[leaving] / pivot;
    for i in [1..rows] do
      if i <> leaving then
        multiplier:= tableau[i][entering];
        if multiplier <> 0 then
          newRow:= [];
          for j in [1..dim] do
            Add(newRow, tableau[i][j]
                 - multiplier * tableau[leaving][j]);
          od;
          tableau[i]:= newRow;
          rhs[i]:= rhs[i] - multiplier * rhs[leaving];
        fi;
      fi;
    od;
    # The entering variable is now basic in the leaving row.
    basis[leaving]:= entering;
  od;
end;

# ----------------------------
# Vertex-loss and two-point thresholds
# ----------------------------

# Test whether m* is a convex combination of the eligible
# points up to d.
WitnessAt:= function(m, primes, S_m, b, d)
  local i, v, x, vectors, D, L, witness;

  D:= Filtered(S_m, x -> x <= d and x <> m);
  vectors:= [];
  for x in D do
    v:= Concatenation([1], ExpVec(x, primes));
    Add(vectors, v);
  od;

  L:= FindConvexCombination(b, vectors);
  if L = fail then
    return fail;
  fi;

  # Only display the positive-weight terms.
  witness:= [];
  for i in [1..Length(D)] do
    if L[i] > 0 then
      Add(witness, [D[i], L[i]]);
    fi;
  od;
  return witness;
end;

# Find the vertex-loss threshold for m within (m..uB].
mu:= function(m, uB)
  local primes, D, S_m, b,
     lo, hi, mid, witness, u, d;
     
  if not IsInt(m) or m < 1 then
    Error("m must be a positive integer");
  fi;
  
  # The zero vector 1* remains a vertex.
  if m = 1 then
    return fail;
  fi;
  
  if not IsInt(uB) or uB < 0 then
    Error("Upper bound must be a nonnegative integer");
  fi;

  u:= uB;
  primes:= Set(FactorsInt(m));
  if (u <= m) or (u > primes[1] * m) then
    u:= primes[1] * m;
  fi;
  
  primes:= Set(FactorsInt(m));
  b:= Concatenation([1], ExpVec(m, primes)); 

  S_m:= SNumbers(primes, u);
  # The candidates
  D:= Filtered(S_m, x -> x > m);

  # If no candidates, set gauranteed upper bound
  # An error will be reported.
  if Length(D) = 0 then
    u:= primes[1] * m;
    S_m:= SNumbers(primes, u);
    D:= Filtered(S_m, x -> x > m);
  fi;
  
  # Binary search for the first feasible candidate.
  lo:= 1;
  hi:= Length(D);
  while lo < hi do
    mid:= QuoInt(lo + hi, 2);
    d:= D[mid];
    witness:= WitnessAt(
      m, primes, S_m, b, d
    );
    if witness = fail then
      lo:= mid + 1;
    else
      hi:= mid;
    fi;
  od;

  # Return the first feasible candidate and a witness.
  d:= D[lo];
  witness:= WitnessAt(m, primes, S_m, b, d);
  if witness = fail then
    Error("There are no candidates in (", m, ",...,", uB, "]");
  fi;
  if uB < d then
    Error("The least feasible candidate is ", d);
  fi;
  return rec(m_bar:= d, witness:= witness);
end;

# Find the two-point threshold for m.
mu2:= function(m)
  local L, D, s, t, i, j, a, b;
     
  if not IsInt(m) or m < 1 then
    Error("m must be a positive integer");
  fi;
  
  # No finite two-point threshold exists for 1.
  if m = 1 then
    return fail;
  fi;
  
  L:= Set(FactorsInt(m));
  # When m a prime power:
  if Length(L) = 1 then
    return L[1] * m;
  fi;
  
  D:= DivisorsInt(m);
  s:= fail;
  t:= fail;
  # Find the smallest ratio b/a among coprime divisor pairs a < b.
  # Compare ratios by cross-multiplication to avoid floating point.
  for i in [1..Length(D) - 1] do
    a:= D[i];
    for j in [i + 1..Length(D)] do
      b:= D[j];
      if Gcd(a, b) = 1 then
        if s = fail or
          b * t < s * a then
          s:= b;
          t:= a;
        fi;
      fi;
    od;
  od;

  # t divides m, so this quotient is an integer.
  return QuoInt(m * s, t);
end;

# ----------------------------
# Vertex labels and counts
# ----------------------------

# Return the vertex labels of V_n and the vertex counts
# through stage n.
Corners:= function(n)
  local tau, primes, isV, vCnts, Cnt,
    m, i, r, d, t, S_m, b, Vn;
     
  if not IsInt(n) or n < 1 then
    Error("n must be a positive integer");
  fi;
  
  # tau[d] contains the labels m for which mu(m) = d.
  tau:= EmptyPlist(n);
  
  # Compute mu(m) and group them into tau-sets.
  # mu2(m) is used to speed up the search.
  for m in [2..n] do
    primes:= Set(FactorsInt(m));
    t:= mu2(m);
    S_m:= SNumbers(primes, Minimum(t, n));
    b:= Concatenation([1], ExpVec(m, primes)); 
    if t > n then
      r:= WitnessAt(
        m, primes, S_m, b, n 
      );
      if r = fail then # n is not feasible
        d:= t;
      else
        r:= mu(m, n);
        d:= r.m_bar;
      fi;
    else
      r:= WitnessAt(
        m, primes, S_m, b, t-1
      );
      if r = fail then # t-1 is not feasible
        d:= t;
      else
        r:= mu(m, t-1);
        d:= r.m_bar;
      fi;
    fi;
    if d <= n then
      if IsBound(tau[d]) then
        Add(tau[d], m);
      else
        tau[d]:= [m];
      fi;
    fi;
  od;
  
  # isV[m] records membership in the current 
  # V_i as i increases.
  isV:= EmptyPlist(n);
  isV[1]:= true;
  vCnts:= EmptyPlist(n);
  vCnts[1]:= 1;
  Cnt:= 1;
  
  for i in [2..n] do
    # Remove labels whose first non-vertex polytope is P_i.
    if IsBound(tau[i]) then
      for m in tau[i] do
        isV[m]:= false;
        Cnt:= Cnt - 1;
      od;
    fi;
    # The newly introduced point i* is a vertex when it first
    # appears.
    isV[i]:= true;
    Cnt:= Cnt + 1;
    vCnts[i]:= Cnt;
  od;
  
  Vn:= Filtered([1..n], m -> isV[m]);
  return rec(
    Vn:= Vn,
    vC:= vCnts
  );
end;;
\end{lstlisting}}{\footnotesize\par}
\end{document}